\documentclass{article}
\usepackage{multicol,graphicx,color}
\usepackage{pslatex}
\usepackage{authblk}
\usepackage{amsthm}
\usepackage{amsmath}
\usepackage{amssymb}
\usepackage{appendix}
\usepackage{indentfirst}
\usepackage{latexsym}
\usepackage{lscape}
\usepackage{epsfig}
\usepackage{amsfonts}
\usepackage{mathrsfs}
\usepackage{enumitem}
\usepackage[numbers,sort&compress]{natbib}
\usepackage[
  hmarginratio={1:1},     
  vmarginratio={1:1},     
  textwidth=15cm,        
  textheight=21cm,
  heightrounded,          
]{geometry}

\usepackage[hidelinks]{hyperref}
\allowdisplaybreaks

\theoremstyle{plain}
\newtheorem{theorem}{Theorem}

\newtheorem{lemma}[theorem]{Lemma}
\newtheorem{proposition}[theorem]{Proposition}
\theoremstyle{definition}
\newtheorem{definition}[theorem]{Definition}

\numberwithin{equation}{section}
\numberwithin{theorem}{section}
\newtheorem{assumption}{Assumption}
\theoremstyle{definition}
\newtheorem{step}{Step}

\author{Yurong Li\footnote{liyurong333@nenu.edu.cn}~~\mbox{and}~~Qun Wang\footnote{wangq199@nenu.edu.cn}}
\affil{School of Mathematics and Statistics, Northeast Normal University, Changchun 130024, Jilin, PR China}
\author{Xiaojun Chang\footnote{changxj100@nenu.edu.cn
(corresponding author)}}
\affil{School of Mathematics and Statistics \& Center for Mathematics and Interdisciplinary Sciences, Northeast Normal University, Changchun 130024, Jilin, PR China}

\title{Normalized ground states for saturable Schr\"odinger equations on noncompact metric graphs with potentials}
\date{}

\begin{document}

\maketitle

	\begin{abstract}
Let $\mathcal G$ be a finite, connected, noncompact
metric graph. We study normalized ground states for
the saturable nonlinear Schr\"odinger equation
\[
Hu+\Gamma\frac{I(x)+|u|^2}{1+I(x)+|u|^2}\,u
=\lambda u,
\qquad
\int_{\mathcal G}|u|^2\,dx=\mu,
\]
where $\mu>0$ is prescribed and $\lambda\in\mathbb R$
is unknown.
Here $H$ is a Schr\"odinger operator with $\delta$-type
vertex conditions and an external potential satisfying
suitable integrability assumptions.
We assume that the bottom of its spectrum is a
negative isolated eigenvalue $-E_0$ and that the
bounded continuous intensity function $I$ approaches
its infimum $I_1>-1$ along each half-line.
For every fixed $\Gamma<0$, we prove that strictly
positive ground states exist for all sufficiently
large masses and for an explicit range of small masses.
If $-E_0(1+I_1)\leq\Gamma<0$, the same conclusion
holds for every $\mu>0$.
In all these cases, minimizing sequences are
precompact in $H^1(\mathcal G)$.
Our approach combines concentration-compactness
on metric graphs with a strict logarithmic scaling
estimate. For large masses, we also exploit the
asymptotic linearity of the nonlinear term and
the negative spectral bottom of $H$.
\end{abstract}

\medskip

{\noindent Keywords:} Normalized ground states; metric graphs;
nonlinear Schr\"odinger equations;
saturable nonlinearities; concentration-compactness.

\noindent\textbf{2020 Mathematics Subject Classification:}
35J10, 35J60, 35Q55, 49J35.

\section{Introduction and main results}\label{introduction}

\noindent
Let $\mathcal{G}$ be a finite, connected, noncompact
metric graph. We investigate the existence of
normalized ground states for the saturable nonlinear
Schr\"odinger equation
\begin{equation}
Hu+\Gamma\frac{I(x)+|u|^2}{1+I(x)+|u|^2}\,u
=\lambda u,\quad \text{a.e. on }\mathcal{G},\ \Gamma<0,
\label{Eq:NLS}
\end{equation}
with $\delta$-type vertex conditions
\begin{equation}
\sum_{e\prec v}\partial_0 u_e(v)
=\alpha(v)u(v),\quad v\in\mathcal{V}.
\label{vert}
\end{equation}
Here $\lambda\in\mathbb{R}$ is an unknown Lagrange
multiplier, $\Gamma$ is the coupling constant,
and $I\in C(\mathcal{G},\mathbb R)$ is a bounded intensity function
satisfying $\inf_{x\in\mathcal{G}}(1+I(x))>0$.
In \eqref{vert}, $e\prec v$ means that the edge $e$
is incident to the vertex $v$,
$\alpha(v)\in\mathbb{R}$ is the $\delta$-coupling
strength at $v$, and $\partial_0$ denotes the
outward derivative at the vertex.
For a self-loop, the outward derivatives at its
two endpoints are counted separately in the sum.

Let $W$ be a real-valued external potential on $\mathcal{G}$
satisfying Assumption~\ref{ass:2} below. The quadratic form
$Q$ defined by
\[
Q[u]:=
\int_{\mathcal{G}}|u'|^2\,dx
+\int_{\mathcal{G}}W|u|^2\,dx
+\sum_{v\in\mathcal{V}}\alpha(v)|u(v)|^2,
\qquad u\in H^1(\mathcal{G}),
\]
is closed and bounded from below on $L^2(\mathcal{G})$.
Hence, there exists a unique self-adjoint
Schr\"odinger operator $H$ associated with $Q$.
On each edge $e$, the action of $H$ is given by
\[
(Hu)_e=-u_e''+W_eu_e.
\]
We refer to Proposition~\ref{prop:strong-domain} for
a precise characterization of $\operatorname{dom}(H)$
under Assumption~\ref{ass:2}.

For any $u\in H^1(\mathcal{G})$, the energy functional
associated with \eqref{Eq:NLS} is defined by
 \begin{equation}
 	E[u]:=Q[u]+\Gamma\int_{\mathcal{G}}\left[|u|^2-\ln\left(1+\frac{|u|^2}{1+I(x)}\right)\right] \, dx.
 	\label{functional}
 \end{equation}
 The mass functional is given by
\[
M[u]:=\int_{\mathcal{G}}|u|^2\,dx.
\]
For a prescribed mass $\mu>0$, a normalized ground
state of \eqref{Eq:NLS} is defined as a minimizer
of the constrained minimization problem
\begin{equation}
m_\mu(\Gamma,I):=
\inf\left\{
E[u]:u\in H^1(\mathcal{G}),\ M[u]=\mu
\right\}.
\label{min question}
\end{equation}

Nonlinear Schr\"odinger equations on metric graphs have
been extensively studied from both the dynamical and
the variational points of view
(see, e.g., \cite{Adami2011,Adami2012,Adami2012A1,Adami2014}).
For problems with prescribed mass, much of the work
on power nonlinearities has focused on the existence
of ground states in the $L^2$-subcritical and
$L^2$-critical regimes
\cite{Adami2015,Adami2017,Dovetta2019}.
We refer to \cite{Pierotti2021} for local minimizers
in the absence of ground states and to
\cite{Borthwick2023,Chang2024,Dovetta2025} for normalized
solutions in the $L^2$-supercritical regime.
Related problems with combined nonlinearities have
been studied in \cite{Li2024,Pierotti2022}.
For nonlinear point interactions on the real line
and on metric graphs, see \cite{Boni2021,Boni2025},
respectively.

We are particularly interested in the range of
masses $\mu>0$ for which \eqref{Eq:NLS} admits
a normalized ground state.
For power-type nonlinearities, the analogous question has
been studied on noncompact metric graphs with
external potentials or vertex interactions.
Adami, Cacciapuoti, Finco, and Noja~\cite{Adami2014A1}
adapted the classical concentration-compactness
lemma (see, e.g., \cite{Cazenave2003}) to star graphs
and proved the existence of ground states for
$L^2$-subcritical power nonlinearities at sufficiently
small masses in the presence of an attractive
$\delta$-interaction.

Cacciapuoti, Finco, and Noja~\cite{Cacciapuoti2017}
subsequently extended this lemma to noncompact
metric graphs with a compact core and at least
one half-line. Under suitable assumptions on the
external potential and the vertex interactions,
they established the existence of ground states
for all sufficiently small masses.
In their analysis, the bottom of the spectrum
of the linear Schr\"odinger operator is assumed
to be a simple isolated negative eigenvalue.
For further results involving potentials or point
interactions, see \cite{Ardila2020,Li2025}.

Unlike the power nonlinearities considered above,
the saturable nonlinearity in \eqref{Eq:NLS} is
asymptotically linear at large amplitudes.
In Euclidean spaces, Schr\"odinger equations with
saturable nonlinearities have been studied both
with and without a prescribed mass constraint
(see, e.g., \cite{Lin2014,Lin2020,Wang2018,Wang2023}).
In particular, Lin, Wang, and Wang~\cite{Lin2017}
studied the problem
\[
-\Delta u+\Gamma\frac{I(x)+|u|^2}{1+I(x)+|u|^2}\,u
=\lambda u,\quad x\in\mathbb R^2,
\qquad
\int_{\mathbb R^2}|u|^2\,dx=1,
\]
where $\Gamma<0$ and $\lambda\in\mathbb R$ is unknown.
For constant $I>-1$, they combined a convexity argument
with the concentration-compactness method of Cazenave
and Lions~\cite{Cazenave1982} to prove the existence of
ground states for $\Gamma<\Gamma^*$, where $\Gamma^*<0$.
When $-1<I_1\leq I(x)\leq I_2$ and
$I(x)\to I_1$ as $|x|\to\infty$, they compared the energy
with that of the constant problem $I\equiv I_1$.

We point out that, for a pure power nonlinearity
$\Gamma|u|^{p-2}u$ with $p>2$, the rescaling $u=\sqrt{\mu}\,v$
reduces the problem with prescribed mass $\mu>0$
to one with unit mass and coupling constant
$\Gamma\mu^{\frac{p-2}{2}}$.
In contrast, the same rescaling in \eqref{Eq:NLS}
leads to
\[
Hv+\Gamma\frac{I(x)+\mu|v|^2}{1+I(x)+\mu|v|^2}\,v
=\lambda v,\qquad M[v]=1.
\]
Thus, the mass parameter $\mu$ cannot be absorbed
into the coupling constant $\Gamma$.

While the results in
\cite{Adami2014A1,Cacciapuoti2017} for power
nonlinearities concern sufficiently small masses,
we show that, under the assumptions stated below,
the saturable problem \eqref{Eq:NLS} admits
normalized ground states for all sufficiently
large masses whenever $\Gamma<0$ is fixed.
We also establish existence for an explicit range
of small masses and, if the coupling is sufficiently
weak, for every prescribed mass.

The energy functional \eqref{functional} is bounded
from below on the constraint $M[u]=\mu$ for every
$\mu>0$. The difficulty in proving that the infimum
in \eqref{min question} is attained lies in the
possible loss of compactness of minimizing sequences.
Indeed, even if vanishing and dichotomy are excluded,
the entire mass may escape to infinity along a
single half-line. This is the so-called runaway
phenomenon.

The lack of homogeneity of the saturable nonlinearity
prevents a direct application of the scaling argument
used in \cite{Cacciapuoti2017} to exclude dichotomy.
We instead establish a strict logarithmic scaling
estimate. To obtain a uniform energy gap, we show
that, for each sufficiently large index, at least
one of the two components in the dichotomy alternative
carries a uniformly positive amount of mass in a
ball of fixed radius.

A further difference concerns the behavior of the
energy at large masses. For a fixed $v\in H^1(\mathcal G)$
with $M[v]=1$, the nonlinear part of the energy
evaluated at $\sqrt{\mu}\,v$ scales as
$\mu^{\frac{p}{2}}$ in the pure power case,
whereas in the saturable case it is
$\Gamma\mu+o(\mu)$ as $\mu\to\infty$.
This allows us to exploit the negative spectral
bottom of $H$ to rule out runaway for all
sufficiently large masses.

Throughout this paper, we work under the following
assumptions, adapted from \cite{Cacciapuoti2017}.

\begin{assumption} \label{ass:1}
	$\mathcal{G}$ is a connected graph with a finite number of edges and vertices, and it is composed of a compact core and at least one half-line.
\end{assumption}
\begin{assumption} \label{ass:2}
	$W = W_+ - W_-$ with $W_\pm \geq 0$, $W_+ \in L^1(\mathcal{G}) + L^\infty(\mathcal{G})$ and $W_- \in L^r(\mathcal{G})$ for some $r \in [1, \infty)$.
\end{assumption}
\begin{assumption} \label{ass:3}
The bottom of the spectrum of $H$ is a negative
isolated eigenvalue, denoted by $-E_0$, with $E_0>0$.
\end{assumption}

In \cite{Cacciapuoti2017}, the admissible range of
integrability exponents for $W_-$ depends on the power
of the nonlinearity. Here any finite $r\geq1$ suffices.

Our first result concerns the case of constant intensity.
\begin{theorem}
	\label{Thm1.1}
Let \(I(x)\equiv I\) for some constant \(I>-1\), and assume that Assumptions~\ref{ass:1}--\ref{ass:3} hold. Set
\[
\Gamma_0=-E_0(1+I)<0,\qquad
\mu^*(\Gamma)=\frac{4\sqrt{3 E_0}(1+I)^{2}}{-\Gamma}>0.
\]
If $\Gamma_0\leq\Gamma<0$, the minimization problem
\eqref{min question} admits a strictly positive minimizer
$u\in H^1(\mathcal{G})$ for every $\mu>0$.
If $\Gamma<\Gamma_0$, there exists
$\mu_{\mathrm L}>\mu^*(\Gamma)$ such that the same conclusion
holds for every
$\mu\in(0,\mu^*(\Gamma)]\cup[\mu_{\mathrm L},\infty)$.
In either case, such a minimizer $u$ solves
\eqref{Eq:NLS} for some $\lambda\in\mathbb{R}$.
Moreover, in the above parameter ranges, every minimizing
sequence for \eqref{min question} is precompact in $H^1(\mathcal{G})$.
\end{theorem}

We briefly outline the proof of Theorem~\ref{Thm1.1}.
Let $\Phi_0$ be an eigenfunction of $H$ corresponding
to $-E_0$, normalized by $M[\Phi_0]=1$.
By testing the energy functional with $\sqrt{\mu}\Phi_0$,
we obtain a strict upper bound on $m_\mu(\Gamma,I)$
that rules out vanishing.
The exclusion of dichotomy, based on the logarithmic
scaling estimate described above, also holds for
every $\mu>0$.

The restrictions on the mass enter only in the
exclusion of runaway. Indeed, the limiting energy
of a runaway minimizing sequence is at least
$\Gamma\mu$. For $\Gamma_0\leq\Gamma<0$ and
every $\mu>0$, we have
\[
E[\sqrt{\mu}\Phi_0]
<\left(-E_0+\frac{\Gamma I}{1+I}\right)\mu
\leq\Gamma\mu.
\]
Moreover, for any fixed $\Gamma<0$,
\[
\lim_{\mu\to\infty}
\frac{E[\sqrt{\mu}\Phi_0]}{\mu}
=\Gamma-E_0<\Gamma.
\]
Thus, runaway is excluded for every $\mu>0$
if $\Gamma_0\leq\Gamma<0$, and for all sufficiently
large masses if $\Gamma<\Gamma_0$.

For $\Gamma<\Gamma_0$ and small masses, the lower
bound $\Gamma\mu$ is no longer sufficient.
We therefore compare the energy of runaway sequences
with the constrained infimum on the real line.
By the sharp one-dimensional Gagliardo--Nirenberg
inequality, we obtain an improved lower bound
leading to the explicit value of $\mu^*(\Gamma)$.

Once compactness has been recovered, we obtain a
minimizer, which we may take to be nonnegative
by passing to its modulus. Its strict positivity
then follows from the edgewise regularity of
functions in $\operatorname{dom}(H)$, the vertex
conditions, and the connectedness of the graph.

Our next result extends Theorem~\ref{Thm1.1} to
intensity functions that approach their infimum
along each half-line.

\begin{theorem}
	\label{Thm1.2}
Suppose that Assumptions~\ref{ass:1}--\ref{ass:3} hold.
Let $I\in C(\mathcal{G},\mathbb R)$ satisfy
$-1<I_1\leq I(x)\leq I_2$ on $\mathcal{G}$ for some
constants $I_1,I_2$, and assume that $I(x)\to I_1$
along each half-line as $x\to\infty$.
Then the conclusions of Theorem~\ref{Thm1.1}
hold with $\Gamma_0$ and $\mu^*(\Gamma)$ replaced by
\[
\Gamma_1=-E_0(1+I_1)
\quad\text{and}\quad
\mu^*(\Gamma)=\frac{4\sqrt{3E_0}(1+I_1)^2}{-\Gamma},
\]
respectively.
\end{theorem}

The key to the proof of Theorem~\ref{Thm1.2}
is the strict energy comparison
\[
m_\mu(\Gamma,I)<m_\mu(\Gamma,I_1)
\]
for $I\not\equiv I_1$ in the above parameter ranges.
To establish this inequality, we use a strictly
positive minimizer for $m_\mu(\Gamma,I_1)$
provided by Theorem~\ref{Thm1.1} as a test function.

By local compactness and the convergence of $I(x)$
to $I_1$ at infinity, the two energy functionals
differ by $o(1)$ along any sequence converging
weakly to zero in $H^1(\mathcal{G})$.
The strict comparison therefore rules out a zero
weak limit of a minimizing sequence.
Using the convexity of $s\mapsto s-\ln(1+s)$,
we further show that any partial loss of mass
would contradict the same inequality.

In Section~\ref{preliminary}, we introduce the
functional setting, characterize the domain of
the Schr\"odinger operator, and collect some
preliminary results. Sections~\ref{section3}
and~\ref{section4} are devoted to the proofs of
Theorems~\ref{Thm1.1} and~\ref{Thm1.2}, respectively.

Throughout the paper, $c$ and $C$ denote generic
positive constants whose values may change from
line to line. We use $\rightharpoonup$ and $\to$
to denote weak and strong convergence, respectively.

\section{Preliminaries}\label{preliminary}\setcounter{equation}{0}

Let $\mathcal{G}=(\mathcal{V},\mathcal{E})$ be a
metric graph satisfying Assumption~\ref{ass:1},
where $\mathcal{V}$ and $\mathcal{E}$ denote the
sets of vertices and edges, respectively.
We write $N=|\mathcal{E}|$.

Each edge $e\in\mathcal{E}$ of length
$L_e\in(0,\infty]$ is identified with the interval
$I_e=[0,L_e]$ if $L_e<\infty$, or with
$I_e=[0,\infty)$ if $L_e=\infty$.
The sets of bounded edges and half-lines are denoted
by $\mathcal{E}^{\mathrm{in}}$ and
$\mathcal{E}^{\mathrm{ex}}$, respectively.
The compact core of $\mathcal{G}$ is obtained by
removing all the half-lines while retaining their
attachment vertices.

We fix a coordinate $x$ on each edge so that the
endpoints of a bounded edge correspond to its
incident vertices and the endpoint of a half-line
corresponds to $x=0$.
The outward derivative at a vertex $v$ is given by
\[
\partial_0u_e(v)=
\begin{cases}
u_e'(0), & \text{if }v\text{ corresponds to }x=0,\\
-u_e'(L_e), & \text{if }v\text{ corresponds to }x=L_e.
\end{cases}
\]
For a self-loop, the outward derivatives at its
two endpoints are counted separately.

A function $u:\mathcal{G}\to\mathbb{C}$ can be
identified with a family of functions
$(u_e)_{e\in\mathcal{E}}$, where
$u_e:I_e\to\mathbb{C}$.
The Lebesgue measure on each edge induces a natural
measure on $\mathcal{G}$.
For $1\leq p\leq\infty$, the space
$L^p(\mathcal{G})$ consists of all functions $u$
such that $u_e\in L^p(I_e)$ for every
$e\in\mathcal{E}$, and is equipped with the norm
\[
\|u\|_{L^p(\mathcal{G})}^p
=\int_{\mathcal{G}}|u|^p\,dx
=\sum_{e\in\mathcal{E}}\|u_e\|_{L^p(I_e)}^p,
\qquad 1\leq p<\infty,
\]
and
\[
\|u\|_{L^\infty(\mathcal{G})}
=\max_{e\in\mathcal{E}}\|u_e\|_{L^\infty(I_e)}.
\]

We equip $L^2(\mathcal{G})$ with the inner product
\[
(u_1,u_2)_{L^2(\mathcal{G})}
=\int_{\mathcal{G}}u_1\overline{u_2}\,dx.
\]
The Hilbert space $H^1(\mathcal{G})$ consists of continuous
functions $u$ on $\mathcal{G}$ with $u_e\in H^1(I_e)$
on each edge, endowed with the norm
\[
\|u\|_{H^1(\mathcal{G})}^2
=\sum_{e\in\mathcal E}\|u_e\|_{H^1(I_e)}^2.
\]

For $x,y\in\mathcal{G}$, let $d(x,y)$ be the
infimum of the lengths of paths joining $x$ and $y$.
For $r>0$, we denote by $B_r(y)$ the open ball
of radius $r$ centered at $y$, that is,
\[
B_r(y):= \{x \in \mathcal{G}\, : \,d(y,x) < r\}.
\]
We define the volume of the ball $B_r(y)$ as
\[\operatorname{Vol}(B_r(y)):=\sum_{e\in\mathcal{E}}\int_{I_e} \left(\textbf{1}_{B_r(y)}\right)_e(x)\,dx,\]
where $\textbf{1}_{B_r(y)}$ is the characteristic function of the set $B_r(y)$. By \cite[Proposition 3.2]{Cacciapuoti2017}, for $0<r<\infty$,
\begin{equation}
\operatorname{Vol}(B_r(y))\leq2Nr.
	\label{vol}
\end{equation}

\begin{lemma}({\cite[Proposition~3.3]{Cacciapuoti2017}})
\label{Lem2.9}
Every bounded sequence in $H^1(\mathcal{G})$ admits a subsequence
that converges weakly in $H^1(\mathcal{G})$ and uniformly on
each fixed ball to the same limit.
\end{lemma}
In particular, if $u_n\rightharpoonup u$ in $H^1(\mathcal{G})$,
then $u_n\to u$ in $L^p(B_r(y))$ for every fixed ball
$B_r(y)$ and every $1\leq p\leq\infty$.
Indeed, by Lemma~\ref{Lem2.9}, every subsequence has a further
subsequence converging uniformly on $B_r(y)$ to $u$, and
by \eqref{vol} the ball has finite measure.

We recall the following Gagliardo--Nirenberg
inequality on noncompact metric graphs.
\begin{lemma}({\cite[Section 2.2]{Cacciapuoti2017}})
	\label{lem:GN}
	Let $\mathcal{G}$ satisfy Assumption~\ref{ass:1}.
For any $2\le q<p\le\infty$,
	there exists a constant $C=C(\mathcal{G},p,q)>0$
	such that
	\begin{equation}
		\|u\|_{L^p(\mathcal{G})}
		\le
		C\|u'\|_{L^2(\mathcal{G})}^\alpha
		\|u\|_{L^q(\mathcal{G})}^{1-\alpha},
		\qquad u\in H^1(\mathcal{G}),
		\label{GN1}
	\end{equation}
	where
	\[
	\alpha=\frac{2}{q+2}
	\left(1-\frac{q}{p}\right).
	\]
	In particular, there exists a constant
	$C=C(\mathcal{G})>0$ such that
	\begin{equation}
		\|u\|_{L^\infty(\mathcal{G})}^2
		\le
		C\|u'\|_{L^2(\mathcal{G})}
		\|u\|_{L^2(\mathcal{G})},
		\qquad u\in H^1(\mathcal{G}).
		\label{GN-endpoint}
	\end{equation}
\end{lemma}

To exclude runaway, we shall also use the sharp
one-dimensional Gagliardo--Nirenberg--Sobolev
inequality.
\begin{lemma}(\cite{Dolbeault2014})\label{one-dimensional1}
	For any $p \in (2, \infty)$, there exists an optimal constant
	$C=C_{GN}(p)>0$ such that, for all $ f \in H^1(\mathbb{R})$,
	\begin{equation}
		\|f\|_{L^p(\mathbb{R})} \leq C \|f'\|_{L^2(\mathbb{R})}^{\theta} \|f\|_{L^2(\mathbb{R})}^{1-\theta},
		\label{one-dimensional}
	\end{equation}
	with $\theta = \frac{p-2}{2p}$. In particular, by \cite[Section~3.1]{Dolbeault2014}, we have $C_{GN}^4(4)=\frac{1}{\sqrt{3}}$.
\end{lemma}

We now give a precise characterization of the
self-adjoint Schr\"odinger operator $H$ and its domain.
By Assumption~\ref{ass:2}, $W\in L^1(\mathcal{G})+L^\infty(\mathcal{G})$.
Indeed, $W_-$ is integrable on $\{W_->1\}$ and bounded
on its complement. By \eqref{GN-endpoint} and Young's inequality,
there exists $C>0$ such that
\[
\left|Q[u]-\|u'\|_{L^2(\mathcal{G})}^2\right|
\leq \frac{1}{2}\|u'\|_{L^2(\mathcal{G})}^2
+C\|u\|_{L^2(\mathcal{G})}^2
\qquad (u\in H^1(\mathcal{G})).
\]
Thus $Q[u]+(C+1)\|u\|_{L^2(\mathcal{G})}^2$ is equivalent
to the squared $H^1(\mathcal{G})$ norm.
It follows that $Q$ is closed and bounded from below
(see also \cite[Remark~2.1]{Cacciapuoti2017}).
Its domain $H^1(\mathcal{G})$ is dense in $L^2(\mathcal{G})$.
By the first representation theorem
(see \cite[Chapter~VI, \S2]{Kato1966}), there exists
a unique self-adjoint operator $H$ associated
with $Q$. Let \(q(u, \varphi)\) be the sesquilinear form obtained by polarizing \(Q\). For $u, \varphi \in H^1(\mathcal{G})$,
 \[q(u, \varphi) = \int_{\mathcal{G}} (u' \overline{\varphi'} + W u \overline{\varphi}) dx + \sum_{v \in \mathcal{V}} \alpha(v) u(v) \overline{\varphi(v)}.\]
Write $W=W_1+W_\infty$, with $W_1\in L^1(\mathcal{G})$
and $W_\infty\in L^\infty(\mathcal{G})$.
By H\"older's inequality and \eqref{GN-endpoint},
there exists a constant $C>0$ such that
\[
|q(u,\varphi)|
\leq C\|u\|_{H^1(\mathcal{G})}
\|\varphi\|_{H^1(\mathcal{G})},
\qquad u,\varphi\in H^1(\mathcal{G}).
\]
Hence, $q$ is continuous on
$H^1(\mathcal{G})\times H^1(\mathcal{G})$.

Moreover, the operator domain is given by
\begin{equation}\label{eq:maximal-domain}
	\operatorname{dom}(H) := \left\{ u \in H^1(\mathcal{G}) : \exists f \in L^2(\mathcal{G}) \text{ such that } q(u,\varphi) = (f, \varphi)_{L^2(\mathcal{G})}, \forall \varphi \in H^1(\mathcal{G}) \right\},
\end{equation}
and for such $u$, we set \(Hu = f\).
\begin{lemma}\label{lem:strong-domain}
	Let \(u \in \operatorname{dom}(H)\) and set \(Hu = f\). For every bounded edge \(e \in \mathcal{E}^{\mathrm{in}}\), we have \(u_e \in W^{2,1}(0, L_e) \cap C^1([0, L_e])\). For every half-line \(e \in \mathcal{E}^{\mathrm{ex}}\) and any \(R>0\), we have \(u_e \in W^{2,1}(0, R) \cap C^1([0, R])\). Consequently, the equation \(-u_e'' + W_e u_e = f_e\) holds almost everywhere, and \(u\) satisfies the \(\delta\)-type vertex conditions \eqref{vert}.
\end{lemma}

\begin{proof}
	Since \(u \in \operatorname{dom}(H)\), we consider an arbitrary
	edge $e\in\mathcal E$ and take a test function
	$\varphi=(\varphi_{e'})_{e'\in\mathcal E}$ such that
	$\varphi_e\in C_c^\infty(0,L_e)$ and
	$\varphi_{e'}=0$ for $e'\ne e$.
	By \eqref{eq:maximal-domain} and integration by parts, we have
	\[
	\int_0^{L_e}u_e\overline{\varphi_e''}\,dx
	=
	\int_0^{L_e}(W_eu_e-f_e)\overline{\varphi_e}\,dx.
	\]
	Since $\varphi_e\in C_c^\infty(0,L_e)$ is arbitrary,
	$W_eu_e-f_e$ is the weak second derivative of $u_e$.
	If $e\in\mathcal{E}^{\mathrm{in}}$, then
$W_e\in L^1(0,L_e)$ by Assumption~\ref{ass:2}.
Since $u_e\in H^1(0,L_e)\subset L^\infty(0,L_e)$
and $f_e\in L^2(0,L_e)\subset L^1(0,L_e)$,
we have
\[
u_e''=W_eu_e-f_e\in L^1(0,L_e).
\]
It follows that
\[
u_e\in W^{2,1}(0,L_e)\subset C^1([0,L_e]).
\]
By the same argument on $(0,R)$, we obtain
$u_e\in W^{2,1}(0,R)\cap C^1([0,R])$
for every $e\in\mathcal{E}^{\mathrm{ex}}$
and every $R>0$.
In particular, the equation
$-u_e''+W_eu_e=f_e$ holds almost everywhere
on each edge.

To verify the vertex conditions, fix $v\in\mathcal{V}$
and choose $\varphi\in H^1(\mathcal{G})$ supported
in a sufficiently small neighborhood of $v$ such that
$\varphi(w)=0$ for every
$w\in\mathcal{V}\setminus\{v\}$.
Integrating by parts, we obtain
	\[
	q(u, \varphi) - (f, \varphi)_{L^2(\mathcal{G})} = \left( \alpha(v)u(v) - \sum_{e \prec v} \partial_0 u_e(v) \right) \overline{\varphi(v)}=0.
	\]
	Since \(\varphi(v)\) can be chosen arbitrarily,
	\[
	\sum_{e \prec v} \partial_0 u_e(v) = \alpha(v)u(v).
	\]
\end{proof}

\begin{proposition}\label{prop:strong-domain}
	The operator domain admits the equivalent characterization
	\begin{equation}
	\operatorname{dom}(H) = \left\{ u \in H^1(\mathcal{G}) :
	\begin{array}{l}
		u_e \in W^{2,1}(0, L_e),  e \in \mathcal{E}^{\mathrm{in}}, \\[2pt]
		u_e|_{(0,R)} \in W^{2,1}(0, R), e \in \mathcal{E}^{\mathrm{ex}}, \forall R>0, \\[2pt]
		(-u_e'' + W_e u_e)_{e \in \mathcal{E}} \in L^2(\mathcal{G}), \\[2pt]
		\displaystyle \sum_{e \prec v} \partial_0 u_e(v) = \alpha(v)u(v), v \in \mathcal{V}.
	\end{array}
	\right\}.
	\label{dom2}
		\end{equation}
\end{proposition}

\begin{proof}Let $u$ belong to the set on the right-hand side
of \eqref{dom2}, and set
\[
f:=(-u_e''+W_eu_e)_{e\in\mathcal{E}}
\in L^2(\mathcal{G}).
\]
To prove that $u\in\operatorname{dom}(H)$,
it suffices to verify the identity
\[
q(u,\varphi)=
\int_{\mathcal{G}}f\overline{\varphi}\,dx
\qquad\text{for every }\varphi\in H^1(\mathcal{G}).
\]
We first consider $\varphi\in H^1(\mathcal{G})$
with compact support. Integrating by parts on
each edge and using the vertex conditions, we obtain
\begin{equation}
		q(u, \varphi) - (f, \varphi)_{L^2(\mathcal{G})}= \sum_{v \in \mathcal{V}} \left( \alpha(v)u(v) - \sum_{e \prec v} \partial_0 u_e(v) \right) \overline{\varphi(v)}= 0.
		\label{id}
	\end{equation}

By density and the continuity of $q$,
\eqref{id} holds for every
$\varphi\in H^1(\mathcal{G})$.
It follows from \eqref{eq:maximal-domain}
that $u\in\operatorname{dom}(H)$ and $Hu=f$.
Together with Lemma~\ref{lem:strong-domain},
this completes the proof.
\end{proof}

We next recall the concentration-compactness lemma on
noncompact metric graphs. We begin with the definition of
the concentration function and the concentrated mass parameter.
\begin{definition}(\cite{Cacciapuoti2017})
For any function $u \in L^2(\mathcal{G})$ and $t>0$, we define the concentration function $\rho(u, t)$ as
	\[
	\rho(u, t) := \sup_{y \in \mathcal{G}} \|u\|_{L^2\left(B_t(y)\right)}^2.
	\]
For any bounded sequence $\{u_n\}\subset L^2(\mathcal{G})$, we define the concentrated mass parameter $ \tau $ as
	\[
	\tau := \lim_{t \to \infty} \liminf_{n \to \infty} \rho(u_n, t).
	\]
	\label{Def3.1}
\end{definition}
\begin{lemma}({\cite[Lemma~3.7]{Cacciapuoti2017}})
	\label{Lem3.3}
	Let $\mu>0$ and let
$\{u_n\}\subset H^1(\mathcal{G})$ be a sequence
such that
\[
M[u_n]\to\mu\quad\text{as }n\to\infty,
\qquad
\sup_{n\in\mathbb{N}}
\|u_n'\|_{L^2(\mathcal{G})}<\infty.
\]
Then there exists a subsequence $\{u_{n_k}\}$
for which the following alternatives hold.

	\begin{enumerate}
		\item[(i)] \textbf{(Compactness)} If $ \tau = \mu $, at least one of the following two cases occurs:
		\begin{enumerate}
			\item[(i$_1$)] \textbf{(Convergence)} There exists a function $ u \in H^1(\mathcal{G}) $ such that $ u_{n_k} \to u $ in $ L^p(\mathcal{G}) $ as $ k \to \infty $ for all $ 2 \le p \le \infty $.
			\item[(i$_2$)] \textbf{(Runaway)} There exists $ e^* \in \mathcal{E}^{\mathrm{ex}} $ such that for any $ t > 0 $,
			\begin{align}
				&\lim_{k \to \infty} \left( \sum_{e \neq e^*} \|(u_{n_k})_e\|_{L^p(I_e)}^p + \|(u_{n_k})_{e^*}\|_{L^p((0,t))}^p \right) = 0
				\quad 2 \le p < \infty,\label{eq:3.3}\\
				&\lim_{k \to \infty} \left( \sum_{e \neq e^*} \|(u_{n_k})_e\|_{L^\infty(I_e)} + \|(u_{n_k})_{e^*}\|_{L^\infty((0,t))} \right) = 0.\label{3.3.1}
			\end{align}
		\end{enumerate}
		\item[(ii)] \textbf{(Vanishing)} If $ \tau = 0 $, then $ u_{n_k} \to 0 $ in $ L^p(\mathcal{G}) $ as $ k \to \infty $ for all $ 2 < p \le \infty $.
		\item[(iii)] \textbf{(Dichotomy)} If $ 0 < \tau < \mu $, then there exist two sequences $ \{v_k\}_{k \in \mathbb{N}} $ and $ \{s_k\}_{k \in \mathbb{N}} $ in $ H^1(\mathcal{G}) $ such that
		\begin{align}
			&\operatorname{supp} v_k \cap \operatorname{supp} s_k = \emptyset,\label{eq:3.4}\\
			&|v_k(x)| + |s_k(x)| \le |u_{n_k}(x)| \quad \forall x \in \mathcal{G},\label{eq:3.5} \\
			&\|v_k\|_{H^1(\mathcal{G})} + \|s_k\|_{H^1(\mathcal{G})} \le c \|u_{n_k}\|_{H^1(\mathcal{G})},\label{eq:3.6} \\
			&\lim_{k \to \infty} M[v_k] = \tau, \quad \lim_{k \to \infty} M[s_k] = \mu - \tau, \label{eq:3.7}\\
			&\liminf_{k \to \infty} \left( \|u_{n_k}'\|_{L^2(\mathcal{G})}^2 - \|v_k'\|_{L^2(\mathcal{G})}^2 - \|s_k'\|_{L^2(\mathcal{G})}^2 \right) \ge 0,\label{eq:3.8} \\
			&\lim_{k \to \infty} \left( \|u_{n_k}\|_{L^p(\mathcal{G})}^p - \|v_k\|_{L^p(\mathcal{G})}^p - \|s_k\|_{L^p(\mathcal{G})}^p \right) = 0 \quad 2 \le p < \infty, \label{eq:3.9}\\
			&\lim_{k \to \infty} \bigl\| |u_{n_k}|^2 - |v_k|^2 - |s_k|^2 \bigr\|_{L^\infty(\mathcal{G})} = 0\label{eq:3.10}.
		\end{align}
	\end{enumerate}
\end{lemma}

The following logarithmic estimate will be used
to exclude dichotomy in the proof of
Theorem~\ref{Thm1.1}.
\begin{lemma}
		\label{Lemln2}
	For $u\geq0$ and $a>0$, define
\[
h(u,a):=-\ln(1+u)+\frac{1}{a}\ln(1+au).
\]
Then, for every $u\geq0$ and $a>1$,
\begin{equation}
h(u,a)\leq0.
\label{ln}
\end{equation}
	Furthermore, for any \(\delta > 0\) and \(\omega > 0\), there exists \(\gamma = \gamma(\delta,\omega) > 0\) such that, for all \(u \ge \delta\) and \(a \ge 1+\omega\),
	\[h(u,a)\leq-\gamma.\]

\end{lemma}
\begin{proof}
For $u>0$ and $a>0$, by the inequality
$\ln(1+x)>\frac{x}{1+x}$ for $x>0$, we have
\[
\frac{\partial h}{\partial a}(u,a)
=
\frac{1}{a^2}
\left(\frac{au}{1+au}-\ln(1+au)\right)<0.
\]
Since $h(u,1)=0$ for $u\geq0$ and $h(0,a)=0$
for $a>0$, it follows that \eqref{ln} holds.

Moreover, for $u>0$ and $a>1$,
\[
\frac{\partial h}{\partial u}(u,a)
=
-\frac{1}{1+u}+\frac{1}{1+au}<0.
\]
Thus, for every $u\geq\delta>0$ and
$a\geq1+\omega>1$, we have
\[
h(u,a)\leq h(u,1+\omega)
\leq h(\delta,1+\omega)<0.
\]
Setting $\gamma=-h(\delta,1+\omega)>0$,
we obtain the desired estimate.
\end{proof}

\section{Proof of Theorem \ref{Thm1.1}}\setcounter{equation}{0}\label{section3}

We apply Lemma~\ref{Lem3.3} to a minimizing sequence
and prove its precompactness by excluding vanishing,
dichotomy and runaway.
\begin{step}
     Energy bounds.
	\label{St1}
\end{step}
By Assumption~\ref{ass:3}, let $\Phi_0$ be an
eigenfunction of $H$ corresponding to $-E_0$,
normalized so that $M[\Phi_0]=1$.
Since $Q[\Phi_0]=-E_0$, we have
\begin{equation}\label{quacd}
E[\sqrt{\mu}\Phi_0]
=-\mu E_0+\frac{\Gamma I}{1+I}\mu
+\Gamma\int_{\mathcal{G}}
\left[
\frac{\mu|\Phi_0|^2}{1+I}
-\ln\left(1+\frac{\mu|\Phi_0|^2}{1+I}\right)
\right]\,dx.
\end{equation}
Using the fact that $\Gamma<0$ and
$s-\ln(1+s)>0$ for $s>0$, we obtain
\begin{equation}\label{mg}
m_\mu(\Gamma,I)
\leq E[\sqrt{\mu}\Phi_0]
<-\mu E_0+\frac{\Gamma I}{1+I}\mu
<\frac{\Gamma I}{1+I}\mu.
\end{equation}

Next, we prove that $m_\mu(\Gamma,I)>-\infty$.
By the form estimate in Section~\ref{preliminary},
there exists $b>0$ such that
\[
Q[u]\geq\frac{1}{2}\|u'\|_{L^2(\mathcal{G})}^2
-b\|u\|_{L^2(\mathcal{G})}^2
\qquad\text{for all }u\in H^1(\mathcal{G}).
\]
Since $\Gamma<0$ and the logarithm in \eqref{functional}
is nonnegative, for $M[u]=\mu$ we obtain
\begin{equation}\label{functional coercive}
E[u]\geq Q[u]+\Gamma\mu
\geq\frac{1}{2}\|u'\|_{L^2(\mathcal{G})}^2+(\Gamma-b)\mu.
\end{equation}
Thus $m_\mu(\Gamma,I)\geq(\Gamma-b)\mu>-\infty$.
Let $\{u_n\}$ be any minimizing sequence, so that
$M[u_n]=\mu$ and $E[u_n]\to m_\mu(\Gamma,I)$.
By \eqref{functional coercive}, it is bounded in $H^1(\mathcal{G})$.
Let $\tau_1$ denote its concentrated mass parameter
as in Definition~\ref{Def3.1}.

\begin{step} Exclusion of vanishing.
	\label{St2}
\end{step}

If vanishing occurs, \(\tau_1=0\). Then by Lemma~\ref{Lem3.3}, there exists a subsequence $\{u_{n_{k}}\}_{k\in \mathbb{N}}$ such that $\|u_{n_{k}}\|_{L^{p}(\mathcal{G})}\rightarrow0$ as $k\rightarrow\infty$ for all $2<p\leq\infty$. Set $r'= \frac{r}{r-1}$ when $r>1$ and $r'=\infty$ when $r=1$.
By the estimate $x^2-\ln(1+x^2)\leq \frac{1}{2}x^4$ and H\"{o}lder's inequality, we have
\begin{align*}
	E[u_{n_k}]&=\int_{\mathcal{G}}|u_{n_k}'|^2 \,dx+\int_{\mathcal{G}}W|u_{n_k}|^2 \,dx+\sum_{v\in\mathcal{V}}\alpha(v)|u_{n_k}(v)|^2+\frac{\Gamma I}{1+I}\int_{\mathcal{G}}|u_{n_k}|^2\,dx\\
	&+\Gamma\int_{\mathcal{G}}\left[\frac{|u_{n_k}|^2}{1+I}-\ln\left(1+\frac{|u_{n_k}|^2}{1+I}\right)\right] \,dx\\
&\geq -\|W_-\|_{L^r(\mathcal{G})}
\|u_{n_k}\|_{L^{2r'}(\mathcal{G})}^2
-\sum_{v\in\mathcal{V}}|\alpha(v)|\|u_{n_k}\|_{L^\infty(\mathcal{G})}^2
+\frac{\Gamma I}{1+I}\mu
+\frac{\Gamma}{2(1+I)^2}\|u_{n_k}\|_{L^4(\mathcal{G})}^4.
\end{align*}
Since $2<2r'\leq\infty$, letting $k\to\infty$, we obtain
\begin{equation}\label{vanishing}
m_\mu(\Gamma,I)\geq\frac{\Gamma I}{1+I}\mu.
\end{equation}
The lower bound \eqref{vanishing} contradicts \eqref{mg}.
\begin{step}
	Exclusion of dichotomy.
	 \label{St3}
\end{step}

Suppose that dichotomy occurs, that is,
$0<\tau_1<\mu$.
By Lemma~\ref{Lem3.3}, we can find a subsequence
$\{u_{n_k}\}$ and two sequences $\{v_k\}$ and
$\{s_k\}$ in $H^1(\mathcal{G})$ satisfying
\eqref{eq:3.4}--\eqref{eq:3.10}. Let $z_k=|u_{n_k}|^2-|v_k|^2-|s_k|^2$. By \eqref{eq:3.5}, we have $	z_k\geq0.$ From \eqref{eq:3.7} and \eqref{eq:3.10},
\begin{equation}
	\lim\limits_{k\to\infty}\|z_k\|_{L^1(\mathcal{G})}=0\quad\text{and}\quad \lim_{k \to \infty} \|z_k\|_{L^\infty(\mathcal{G})}=0.
	\label{zk}
\end{equation}
We first show that
\begin{equation}
	\limsup_{k\to\infty} \left( E[v_k] + E[s_k] \right) \le m_\mu(\Gamma,I).
	\label{ineq:limsup}
\end{equation}
Since $m_\mu(\Gamma,I)=\lim\limits_{k\to\infty}E[u_{n_k}]$,
it suffices to prove that
\begin{equation}
\liminf_{k\to\infty}
\left(E[u_{n_k}]-E[v_k]-E[s_k]\right)\geq0.
\label{ineq:liminf}
\end{equation}

Under Assumption~\ref{ass:2}, we can write
$W=W_1+W_\infty$, where
$W_1\in L^1(\mathcal{G})$ and
$W_\infty\in L^\infty(\mathcal{G})$.
By \eqref{zk}, we have
\begin{equation}
\begin{aligned}
\left|\int_{\mathcal{G}}Wz_k\,dx\right|
&\leq
\|W_1\|_{L^1(\mathcal{G})}
\|z_k\|_{L^\infty(\mathcal{G})}\\
&\quad+
\|W_\infty\|_{L^\infty(\mathcal{G})}
\|z_k\|_{L^1(\mathcal{G})}
\to0.
\end{aligned}
\label{inq:W}
\end{equation}

Since $v_k$ and $s_k$ have disjoint supports,
we have
\[
\ln\left(1+\frac{|v_k|^2+|s_k|^2}{1+I}\right)
=
\ln\left(1+\frac{|v_k|^2}{1+I}\right)
+\ln\left(1+\frac{|s_k|^2}{1+I}\right)
\]
almost everywhere on $\mathcal{G}$.
By \eqref{eq:3.4}--\eqref{eq:3.5},
\eqref{eq:3.8}--\eqref{eq:3.10} and \eqref{inq:W},
it follows that
\[
\begin{aligned}
&\liminf_{k\to\infty}
\left(E[u_{n_k}]-E[v_k]-E[s_k]\right)\\
&\geq -\Gamma\liminf_{k\to\infty}
\int_{\mathcal{G}}
\left[
\ln\left(1+\frac{|u_{n_k}|^2}{1+I}\right)
-\ln\left(1+\frac{|v_k|^2+|s_k|^2}{1+I}\right)
\right]\,dx\\
&\geq0.
\end{aligned}
\]
Thus, \eqref{ineq:liminf} holds.

For all sufficiently large $k$, let $\delta_k = \sqrt{\frac{\mu}{M[v_k]}}$. Then $M[\delta_k v_k] = \mu$. By the definition of $E$, we obtain
\[\begin{aligned}
	E[v_k]&=\frac{1}{\delta_k^2}E[\delta_k v_k]-\Gamma\int_{\mathcal{G}}\ln\left(1+\frac{|v_k|^2}{1+I}\right) \,dx +\frac{1}{\delta_k^2}\Gamma\int_{\mathcal{G}}\ln\left(1+\frac{\delta_k^2|v_k|^2}{1+I}\right) \,dx\\
	&\geq\frac{m_{\mu}(\Gamma, I)}{\delta_k^2}-\Gamma\int_{\mathcal{G}}\ln\left(1+\frac{|v_k|^2}{1+I}\right) \,dx +\frac{1}{\delta_k^2}\Gamma\int_{\mathcal{G}}\ln\left(1+\frac{\delta_k^2|v_k|^2}{1+I}\right) \,dx:=\frac{m_{\mu}(\Gamma, I)}{\delta_k^2}+\Gamma A_k.
\end{aligned}\]
Similarly, set $\gamma_k = \sqrt{\frac{\mu}{M[s_k]}}$. Then $M[\gamma_k s_k] = \mu$ and
\[	E[s_k]\geq\frac{m_\mu(\Gamma,I)}{\gamma_k^2}-\Gamma\int_{\mathcal{G}}\ln\left(1+\frac{|s_k|^2}{1+I}\right) \,dx +\frac{1}{\gamma_k^2}\Gamma\int_{\mathcal{G}}\ln\left(1+\frac{\gamma_k^2|s_k|^2}{1+I}\right) \,dx:=\frac{m_{\mu}(\Gamma, I)}{\gamma_k^2}+\Gamma B_k.\]
By \eqref{eq:3.7}, we have
\[
\frac{1}{\delta_k^2}+\frac{1}{\gamma_k^2}
=\frac{M[v_k]+M[s_k]}{\mu}\to1.
\]
It follows that
\begin{equation}
	\liminf_{k\rightarrow\infty}(E[v_k]+E[s_k])\geq m_\mu(\Gamma,I) + \liminf_{k\rightarrow\infty} \Gamma \left(A_k+B_k\right).
	\label{2}
\end{equation}
To exclude dichotomy, it remains to show that
\begin{equation}
\liminf_{k\to\infty}\Gamma(A_k+B_k)>0.
\label{J_k}
\end{equation}
Indeed, if \eqref{J_k} holds, then \eqref{2}
contradicts \eqref{ineq:limsup}.

To prove \eqref{J_k}, we first show that there
exist $R>0$, $\alpha_1>0$ and a sequence
$\{x_k\}\subset\mathcal{G}$ such that, for all
sufficiently large $k$,
\begin{equation}
\int_{B_R(x_k)}|v_k|^2\,dx\geq\alpha_1
\quad\text{or}\quad
\int_{B_R(x_k)}|s_k|^2\,dx\geq\alpha_1.
\label{eq:integral}
\end{equation}
Since $\tau_1>0$, by the definition of $\tau_1$,
we can choose $R>0$ such that
\[
\liminf_{n\to\infty}\rho(u_n,R)
>\frac{\tau_1}{2}.
\]
It follows from the definition of $\rho$ that,
for all sufficiently large $k$, there exists
$x_k\in\mathcal{G}$ such that
\[
\int_{B_R(x_k)}|u_{n_k}|^2\,dx
\geq\frac{\tau_1}{2}.
\]
By \eqref{zk}, we obtain
\[
\begin{aligned}
\int_{B_R(x_k)}
\left(|v_k|^2+|s_k|^2\right)\,dx
&=\int_{B_R(x_k)}|u_{n_k}|^2\,dx
-\int_{B_R(x_k)}z_k\,dx\\
&\geq\frac{\tau_1}{2}
-\|z_k\|_{L^1(\mathcal{G})}\\
&\geq\frac{\tau_1}{4}
\end{aligned}
\]
for all sufficiently large $k$.
Thus, \eqref{eq:integral} holds with
$\alpha_1=\frac{\tau_1}{8}$.

Fix a sufficiently large $k$ and suppose that
the first inequality in \eqref{eq:integral} holds. Set
\[
\eta_k = \sqrt{\frac{\alpha_1}{2\,\operatorname{Vol}(B_R(x_k))}}, \qquad
J_k = \bigl\{ x \in B_R(x_k) : |v_k(x)| \ge \eta_k \bigr\}.
\]
By \eqref{vol}, we have
\[
\eta_k\geq
\sqrt{\frac{\alpha_1}{4NR}}
=:\eta^*>0.
\]
Thus,
\begin{equation}
\frac{|v_k|^2}{1+I} \ge \frac{{\eta^*}^2}{1+I} > 0 \qquad \text{on } J_k.
\label{lower}
\end{equation}
By \eqref{eq:3.7} and $0<\tau_1<\mu$, there exist constants \(\omega_1, \omega_2 > 0\) such that for all sufficiently large \(k\),
\begin{equation}
	\delta_k^2 \ge 1 + \omega_1 > 1 \quad\text{and}\quad \gamma_k^2 \ge 1 + \omega_2 > 1.
	\label{delta}
\end{equation}

By \eqref{GN-endpoint} and \eqref{eq:3.6},
there exists a constant $C>0$, independent of $k$,
such that
\[
\|v_k\|_{L^\infty(\mathcal{G})}
+\|s_k\|_{L^\infty(\mathcal{G})}\leq C.
\]
By the definition of $J_k$, we obtain
\[
\begin{aligned}
\alpha_1
&\leq\int_{B_R(x_k)}|v_k|^2\,dx\\
&=\int_{J_k}|v_k|^2\,dx
+\int_{B_R(x_k)\setminus J_k}|v_k|^2\,dx\\
&\leq C^2|J_k|
+\eta_k^2\operatorname{Vol}(B_R(x_k))\\
&=C^2|J_k|+\frac{\alpha_1}{2}.
\end{aligned}
\]
Consequently,
\begin{equation}
|J_k|\geq\frac{\alpha_1}{2C^2}>0.
\label{measure}
\end{equation}

Finally, by \eqref{lower}, \eqref{delta}, \eqref{measure} and Lemma~\ref{Lemln2}, there exists $\gamma>0$ such that
\begin{align*}
	A_k &=\int_{\mathcal{G}} h\left(\frac{|v_k|^2}{1+I},\delta_k^2\right) \,dx= \int_{J_k} h\left(\frac{|v_k|^2}{1+I},\delta_k^2\right) \,dx + \int_{\mathcal{G}\setminus J_k} h\left(\frac{|v_k|^2}{1+I},\delta_k^2\right) \,dx \le \int_{J_k} (-\gamma) \,dx\\
	&= -\gamma\,|J_k|\le -\gamma\frac{\alpha_1}{2C^2} < 0,
\end{align*}
and
\[B_k =\int_{\mathcal{G}}h\left(\frac{|s_k|^2}{1+I},\gamma_k^2\right) \,dx \leq0.\]
Hence, \[\Gamma(A_k+B_k) \geq -\Gamma\gamma\frac{\alpha_1}{2C^2} > 0.\]
If the second inequality in \eqref{eq:integral} holds,
by interchanging $v_k$ and $s_k$ in the preceding
argument, we obtain
\[
\Gamma(A_k+B_k) \geq -\Gamma\widetilde\gamma\frac{\alpha_1}{2C^2} > 0
\]
for some $\widetilde\gamma>0$ independent of $k$.
 Set
\[
C_1 = \min\left\{ -\Gamma\gamma\frac{\alpha_1}{2C^2}, -\Gamma\widetilde\gamma\frac{\alpha_1}{2C^2} \right\} > 0.
\]
It follows that
\[
\liminf_{k\to\infty}\Gamma(A_k+B_k)\geq C_1>0.
\]
This proves \eqref{J_k}.
\begin{step}
	Exclusion of runaway.
	\label{St4}
\end{step}
By Steps~\ref{St2} and~\ref{St3}, we have $\tau_1=\mu$.
Suppose, by contradiction, that a subsequence
$\{u_{n_k}\}$ is runaway along a half-line
$e^*\in\mathcal{E}^{\mathrm{ex}}$.
By \eqref{eq:3.3} and \eqref{3.3.1},
$u_{n_k}\to0$ uniformly on every compact subset
of $\mathcal{G}$.
In particular, $u_{n_k}(v)\to0$ for every
$v\in\mathcal{V}$.

Let $r'$ be as in Step~\ref{St2}. Since
$W_-\in L^r(\mathcal{G})$, for every $\varepsilon>0$
there exists a compact subset $K$ of $\mathcal{G}$
such that $\|W_-\|_{L^r(\mathcal{G}\setminus K)}
<\varepsilon$.
By H\"older's inequality,
\[
\int_{\mathcal{G}}W_-|u_{n_k}|^2\,dx
\leq
\|W_-\|_{L^1(K)}
\|u_{n_k}\|_{L^\infty(K)}^2+
\|W_-\|_{L^r(\mathcal{G}\setminus K)}
\|u_{n_k}\|_{L^{2r'}(\mathcal{G})}^2.
\]
Since $\{u_{n_k}\}$ is bounded in
$H^1(\mathcal{G})$, it follows that
$\limsup_{k\to\infty}
\int_{\mathcal{G}}W_-|u_{n_k}|^2\,dx
\leq C\varepsilon$.
By the arbitrariness of $\varepsilon$, we obtain
\begin{equation}
	\lim\limits_{k\to \infty} u_{n_k}(v)=0\quad\forall v\in\mathcal{V}\qquad\text{and}\qquad\lim\limits_{k\to\infty}\int_{\mathcal{G}}W_-|u_{n_k}|^2 \,dx=0.\label{two limits2}
\end{equation}
Moreover, by \eqref{eq:3.3} and the inequality
$0\leq s-\ln(1+s)\leq\frac{1}{2}s^2$ for $s\geq0$,
we have, for every $e\neq e^*$,
\begin{equation}
\begin{aligned}
0\leq
\int_{I_e}
\left[
\frac{|(u_{n_k})_e|^2}{1+I}
-\ln\left(1+\frac{|(u_{n_k})_e|^2}{1+I}\right)
\right]\,dx\leq\frac{1}{2(1+I)^2}
\int_{I_e}|(u_{n_k})_e|^4\,dx
\to0.
\end{aligned}
\label{3.22}
\end{equation}
Hence, by \eqref{eq:3.3}, \eqref{two limits2} and \eqref{3.22},
\begin{equation}
	\begin{split}
		\liminf_{k\to\infty} E[u_{n_k}]\geq\liminf_{k\to\infty}\Bigg\{& \int_{0}^{\infty}|(u_{n_k})'_{e^*}|^2\, dx
		+ \frac{\Gamma I}{1+I}\int_{0}^{\infty}|(u_{n_k})_{e^*}|^2\, dx\\ &+\Gamma\int_{0}^{\infty}\Bigg[\frac{|(u_{n_k})_{e^*}|^2}{1+I}-\ln\Bigg(1+\frac{|(u_{n_k})_{e^*}|^2}{1+I}\Bigg)\Bigg]\, dx \Bigg\}.
	\end{split}
	\label{runaway2}
\end{equation}
Since $\Gamma<0$ and $I>-1$, for every $t\geq0$,
\[
\Gamma\left[t-\ln\left(1+\frac{t}{1+I}\right)\right]
\geq\Gamma t.
\]
By \eqref{eq:3.3} and \eqref{runaway2},
it follows that $m_\mu(\Gamma,I)\geq\Gamma\mu$.
Combining this with \eqref{mg}, we obtain
\begin{equation}
-\mu E_0+\frac{\Gamma I}{1+I}\mu
>m_\mu(\Gamma,I)\geq\Gamma\mu,
\label{big mass}
\end{equation}
and hence
\[
-\mu E_0>\frac{\Gamma}{1+I}\mu.
\]

Recall that $\Gamma_0=-E_0(1+I)$.
When $\Gamma_0\leq\Gamma<0$, for any $\mu>0$,
\begin{equation*}
	-\mu E_0\leq\frac{\Gamma}{1+I}\mu.
\end{equation*}
Hence, runaway is excluded for every $\mu>0$
if $\Gamma_0\leq\Gamma<0$.

Suppose now that $\Gamma<\Gamma_0$.
Under the standing assumption that a minimizing subsequence
is runaway, we claim that
\begin{equation}
	m_\mu(\Gamma,I)\geq m_{\mathbb{R},\mu}(\Gamma,I),
	\label{minR}
\end{equation}
where
\begin{equation}
	\begin{split}
		m_{\mathbb{R},\mu}(\Gamma,I):=\inf \bigg\{ & \int_\mathbb{R} |\psi'|^2 \, dx + \frac{\Gamma I}{1+I}\int_\mathbb{R} |\psi|^2 \, dx  + \Gamma\int_\mathbb{R}\bigg[\frac{|\psi|^2}{1+I}-\ln\left(1+\frac{|\psi|^2}{1+I}\right)\bigg] \, dx
		:\\
		&  \psi\in H^1(\mathbb{R}),\ \|\psi\|_{L^2(\mathbb{R})}^2=\mu \bigg\}.
	\end{split}
	\label{linmin}
\end{equation}
Let $\chi : [0,\infty) \to [0, 1]$ be a function such that $ \chi \in C^\infty\left([0,\infty)\right) $, $ \chi(0)=0 $, and $ \chi(x) = 1 $ for all $ x \geq 1 $. Hence, $\|\chi\|_{L^{\infty}([0,\infty))} \le 1$ and $\|\chi'\|_{L^{\infty}([0,\infty))} \le C$. Define
\[
\psi_k(x) := \chi(x)(u_{n_k})_{e^*}(x),\qquad x\in[0,\infty).
\]
We claim that $\psi_k$ has the following properties.
\begin{itemize}
	\item [(i)] $\psi_k(0)=0$ and $\|\psi'_k\|_{L^2([0,\infty))}^2\leq C$ for some $C>0$.
	\item[(ii)]\begin{equation}
		\lim\limits_{k\to\infty}\|u_{n_k}\|_{L^2(\mathcal{G})}^2=\lim\limits_{k\to\infty}\|(u_{n_k})_{e^*}\|_{L^2([0,\infty))}^2=\lim\limits_{k\to\infty}\|\psi_k\|_{L^2([0,\infty))}^2=\mu.\label{ii2}
	\end{equation}
	\item[(iii)] \begin{equation}
		\liminf\limits_{k\to\infty}\left[\int_{0}^{\infty}|(u_{n_k})'_{e^*}|^2\,dx-\int_{0}^{\infty}|\psi'_k|^2\,dx\right]\geq0.\label{iii}
	\end{equation}
	\item[(iv)] \begin{equation}
		\lim\limits_{k\to\infty}\int_{0}^{\infty}\left[\frac{|\left(u_{n_k}\right)_{e^*}|^2}{1+I}-\frac{|\psi_k|^2}{1+I}+\ln\left(1+\frac{|\psi_k|^2}{1+I}\right)-\ln\left(1+\frac{|\left(u_{n_k}\right)_{e^*}|^2}{1+I}\right)\right]\,dx=0.\label{iv}
	\end{equation}
\end{itemize}

Write $w_k=(u_{n_k})_{e^*}$. By the definition of $\chi$
and the boundedness of $\{w_k\}$ in $H^1(0,\infty)$,
we obtain (i). By \eqref{eq:3.3} and $M[u_{n_k}]=\mu$,
\[
\|w_k\|_{L^2(0,1)}\to0,\qquad
\|w_k\|_{L^2(0,\infty)}^2\to\mu.
\]
Since $0\leq\chi\leq1$ and $\chi=1$ on $[1,\infty)$,
it follows that \eqref{ii2} holds. Moreover,
\[
\|\chi'w_k\|_{L^2(0,\infty)}
\leq\|\chi'\|_{L^\infty(0,1)}\|w_k\|_{L^2(0,1)}\to0.
\]
By the product rule and the boundedness of
$\{w_k'\}$ in $L^2(0,\infty)$, we obtain
\[
\|\psi_k'\|_{L^2(0,\infty)}^2
=\|\chi w_k'\|_{L^2(0,\infty)}^2+o(1)
\leq\|w_k'\|_{L^2(0,\infty)}^2+o(1).
\]
Thus, \eqref{iii} holds.
To prove \eqref{iv}, let $f(s)=s-\ln(1+s)$ for $s\geq0$.
Since $f$ is nondecreasing and $0\leq f(s)\leq\frac{1}{2}s^2$,
by \eqref{eq:3.3} we obtain
\[
0\leq
\int_0^\infty\left[
f\left(\frac{|w_k|^2}{1+I}\right)
-f\left(\frac{|\psi_k|^2}{1+I}\right)\right]\,dx
\leq\frac{1}{2(1+I)^2}\int_0^1|w_k|^4\,dx\to0,
\]
where we used $\psi_k=w_k$ on $[1,\infty)$.
This proves \eqref{iv}.
For all sufficiently large $k$, set
\[
a_k=\frac{\sqrt{\mu}}{\|\psi_k\|_{L^2(0,\infty)}},
\qquad \widetilde{\psi}_k=a_k\psi_k.
\]
Then $\|\widetilde{\psi}_k\|_{L^2(0,\infty)}^2=\mu$
and, by \eqref{ii2},
\begin{equation}\label{adjust}
a_k\to1.
\end{equation}
Let $F_I(t)=t-\ln(1+\frac{t}{1+I})$ for $t\geq0$.
By \eqref{adjust} and (i), we have
\[
\left|\|\widetilde{\psi}_k'\|_{L^2(0,\infty)}^2
-\|\psi_k'\|_{L^2(0,\infty)}^2\right|
=|a_k^2-1|\|\psi_k'\|_{L^2(0,\infty)}^2\to0.
\]
Since $|F_I'(t)|\leq 1+\frac{1}{1+I}$, by the mean value
theorem and \eqref{ii2}, we obtain
\[
\int_0^\infty
\left|F_I(|\widetilde{\psi}_k|^2)-F_I(|\psi_k|^2)\right|\,dx
\leq\left(1+\frac{1}{1+I}\right)|a_k^2-1|
\|\psi_k\|_{L^2(0,\infty)}^2\to0.
\]
Since $\widetilde{\psi}_k(0)=0$, its extension by zero
to $\mathbb{R}$ belongs to $H^1(\mathbb{R})$ and has mass $\mu$.
Therefore, by \eqref{runaway2} and \eqref{ii2}--\eqref{adjust},
we obtain
\begin{align*}
	&\liminf_{k \to \infty} E[u_{n_k}]\\
	&\geq \liminf_{k\to\infty}\bigg\{\int_{0}^{\infty}|\psi'_k|^2\,dx+\frac{\Gamma I}{1+I}\int_{0}^{\infty}|\psi_k|^2\, dx+\Gamma\int_{0}^{\infty}\left[\frac{|\psi_k|^2}{1+I}-\ln\left(1+\frac{|\psi_k|^2}{1+I}\right)\right]\,dx\bigg\}\\
	&=\liminf_{k\to\infty}\bigg\{\int_{0}^{\infty}|\widetilde{\psi}_k'|^2\,dx+\frac{\Gamma I}{1+I}\int_{0}^{\infty}|\widetilde{\psi}_k|^2\,dx+\Gamma\int_{0}^{\infty}\left[\frac{|\widetilde{\psi}_k|^2}{1+I}-\ln\left(1+\frac{|\widetilde{\psi}_k|^2}{1+I}\right)\right]\,dx\bigg\}\\
&\geq m_{\mathbb{R},\mu}(\Gamma,I).
\end{align*}
Hence, \eqref{minR} holds.

We next estimate the infimum in \eqref{linmin}.
Let $\psi\in H^1(\mathbb{R})$ with
$\|\psi\|_{L^2(\mathbb{R})}^2=\mu$.
Since $\Gamma<0$, by the inequality
$s-\ln(1+s)\leq\frac{1}{2}s^2$ for $s\geq0$ and
\eqref{one-dimensional} in Lemma~\ref{one-dimensional1}
with $p=4$, we obtain
\begin{align*}
	&\int_\mathbb{R} |\psi'|^2 \, dx +\frac{\Gamma I}{1+I}\int_\mathbb{R} |\psi|^2 \, dx + \Gamma\int_\mathbb{R}\left[\frac{|\psi|^2}{1+I}-\ln\left(1+\frac{|\psi|^2}{1+I}\right)\right] \, dx\\
	&\geq\int_\mathbb{R} |\psi'|^2 \, dx +\frac{\Gamma I}{1+I}\mu +\frac{\Gamma}{2(1+I)^2}\int_\mathbb{R} |\psi|^4 \, dx\geq\|\psi'\|_{L^2(\mathbb{R})}^2 +\frac{\Gamma I}{1+I}\mu +\frac{\Gamma}{2\sqrt{3}(1+I)^2} \mu^{\frac{3}{2}}\|\psi'\|_{L^2(\mathbb{R})}\\
	&\geq-\frac{\Gamma^2}{48(1+I)^4}\mu^3+\frac{\Gamma I}{1+I}\mu,
\end{align*}
where we have completed the square in the last step.
By taking the infimum, we obtain
\begin{equation}
	m_{\mathbb{R},\mu}(\Gamma,I)\geq-\frac{\Gamma^2}{48(1+I)^4}\mu^3+\frac{\Gamma I}{1+I}\mu.\label{lin}
\end{equation}

By \eqref{mg}, \eqref{minR} and \eqref{lin}, we have
\[
-\mu E_0>-\frac{\Gamma^2}{48(1+I)^4}\mu^3,
\]
and hence
\[
\mu>\frac{4\sqrt{3E_0}(1+I)^2}{-\Gamma}
=\mu^*(\Gamma).
\]
Thus, runaway is excluded for
$0<\mu\leq\mu^*(\Gamma)$.

It remains to consider the case of large masses.
By \eqref{quacd}, we have
\[
\frac{m_\mu(\Gamma,I)}{\mu}
\leq -E_0+\Gamma
-\frac{\Gamma}{\mu}\int_{\mathcal{G}}
\ln\left(1+\frac{\mu|\Phi_0|^2}{1+I}\right)\,dx.
\]
Since
\[
0\leq
\frac{1}{\mu}
\ln\left(1+\frac{\mu|\Phi_0|^2}{1+I}\right)
\leq\frac{|\Phi_0|^2}{1+I}
\]
and the middle term converges to zero almost everywhere
as $\mu\to\infty$, it follows from the dominated
convergence theorem that
\[
\limsup_{\mu\to\infty}
\frac{m_\mu(\Gamma,I)}{\mu}
\leq -E_0+\Gamma<\Gamma.
\]
Consequently, there exists
$\mu_{\mathrm L}>\mu^*(\Gamma)$ such that
\[
m_\mu(\Gamma,I)<\Gamma\mu
\qquad\text{for every }\mu\geq\mu_{\mathrm L},
\]
which contradicts \eqref{big mass}.
\begin{step}
Existence of a minimizer.
	\label{St5}
\end{step}
Let $\Gamma$ and $\mu$ satisfy the conditions of
Theorem~\ref{Thm1.1}.
By Steps~\ref{St1}--\ref{St4} and Lemma~\ref{Lem3.3},
there exist a subsequence $\{u_{n_k}\}$ and
$u\in H^1(\mathcal{G})$ such that
\[
u_{n_k}\rightharpoonup u
\quad\text{in }H^1(\mathcal{G})
\qquad\text{and}\qquad
u_{n_k}\to u
\quad\text{in }L^p(\mathcal{G})
\]
for all $2\leq p\leq\infty$.
In particular, $M[u]=\mu$.

Since $|u_{n_k}|^2\to |u|^2$ in $L^1(\mathcal{G})$
and the map $t\mapsto t-\ln(1+\frac{t}{1+I})$
is Lipschitz continuous on $[0,\infty)$, we obtain
\begin{equation}
\lim_{k \to \infty} \int_{\mathcal{G}} \left[ |u_{n_k}|^2 - \ln\left(1 + \frac{|u_{n_k}|^2}{1 + I}\right) \right] \, dx= \int_{\mathcal{G}} \left[ |u|^2 - \ln\left(1 + \frac{|u|^2}{1 + I}\right) \right] \, dx.
	\label{nonlinear}
\end{equation}
Moreover, by the uniform convergence of $u_{n_k}$ to $u$,
we have
\begin{equation}
	\lim\limits_{k\to\infty}\sum_{v\in\mathcal{V}}\alpha(v)|u_{n_k}(v)|^2=\sum_{v\in\mathcal{V}}\alpha(v)|u(v)|^2\label{vertice}.
\end{equation}
Writing $W=W_1+W_\infty$ as in Section~\ref{preliminary},
we obtain, as $k\to\infty$,
\begin{align*}
	&\left|\int_{\mathcal{G}}W \left(\left|u_{n_k}\right|^2-|u|^2\right) \, dx\right|
	\leq\int_{\mathcal{G}}\left|W_1 \left(\left|u_{n_k}\right|^2-|u|^2\right) \right|  \, dx +\int_{\mathcal{G}}\left| W_\infty \left(\left|u_{n_k}\right|^2-|u|^2\right) \right| \, dx\\
	&\leq\|W_1\|_{L^1(\mathcal{G})}\left(\|u_{n_k}\|_{L^\infty(\mathcal{G})}+\|u\|_{L^\infty(\mathcal{G})}\right) \|u_{n_k}-u\|_{L^\infty(\mathcal{G})}\\
	&+\|W_\infty\|_{L^\infty(\mathcal{G})}\left(\|u_{n_k}\|_{L^2(\mathcal{G})}+\|u\|_{L^2(\mathcal{G})}\right) \|u_{n_k}-u\|_{L^2(\mathcal{G})}
	\to0,
\end{align*}
and hence
\begin{equation}
	\lim\limits_{k\to\infty}\int_{\mathcal{G}} W\left|u_{n_k}\right|^2 \, dx=\int_{\mathcal{G}} W |u|^2 \, dx.
	\label{W}
\end{equation}
Finally, by the weak lower semicontinuity of the $L^2$ norm,
we have
\begin{equation}
	\liminf\limits_{k\to\infty}\int_{\mathcal{G}}|u_{n_k}'|^2 \, dx \geq \int_{\mathcal{G}}|u'|^2 \, dx.
	\label{dao}
\end{equation}
By \eqref{nonlinear}--\eqref{dao} and $M[u]=\mu$, we obtain
\[
m_\mu(\Gamma,I)=\lim_{k\to\infty}E[u_{n_k}]
\geq E[u]\geq m_\mu(\Gamma,I).
\]
Thus, $E[u]=m_\mu(\Gamma,I)$.
Since $E[u_{n_k}]\to E[u]$, it follows from
\eqref{nonlinear}--\eqref{W} that
\[
\|u_{n_k}'\|_{L^2(\mathcal{G})}
\to\|u'\|_{L^2(\mathcal{G})}.
\]
Hence, $u_{n_k}\to u$ in $H^1(\mathcal{G})$.
Since the same argument applies to every subsequence
of $\{u_n\}$, the minimizing sequence is precompact
in $H^1(\mathcal{G})$.
\begin{step}
	Strict positivity of nonnegative minimizers.
	\label{St6}
\end{step}
By the diamagnetic inequality, $E[|u|] \le E[u]$.
Since $M[|u|] = M[u] = \mu$, \(|u|\) is also a minimizer. We may assume without loss of generality that $u \ge 0$.
We regard $H^1(\mathcal{G})$ as a real Hilbert space.
Since $q$ is continuous and the map
\[
g(z)=\frac{I+|z|^2}{1+I+|z|^2}z
\]
is globally Lipschitz, the energy functional $E$
belongs to $C^1(H^1(\mathcal{G}),\mathbb{R})$.
Since $M'[u]u=2\mu>0$, by the Lagrange multiplier theorem,
there exists $\lambda\in\mathbb{R}$ such that
$E'[u]=\lambda M'[u]$.
Testing this identity with $\varphi$ and $i\varphi$,
we obtain
\[
q(u, \varphi) + \Gamma \int_{\mathcal{G}} g(u) \overline{\varphi} \, dx
= \lambda \int_{\mathcal{G}} u \overline{\varphi} \, dx.
\]
Since \(\lambda u - \Gamma g(u) \in L^2(\mathcal{G})\), \(u \in \operatorname{dom}(H)\) and \(Hu = \lambda u - \Gamma g(u)\). By Lemma~\ref{lem:strong-domain}, the equation \(u_e'' = F_e u_e\) holds almost everywhere on each edge, where
\[
F_e = W_e + \Gamma\frac{I+|u_e|^2}{1+I+|u_e|^2} - \lambda.
\]

We now prove $u>0$. Suppose that \(u(x_0) = 0\) for some \(x_0 \in \mathcal{G}\). If \(x_0\) lies in the interior of a bounded edge \(e\), \(F_e \in L^1(0, L_e)\) and \(u_e \in W^{2,1}(0, L_e) \cap C^1([0, L_e])\). Since $u\geq0$, \(u_e'(x_0) = 0\).
For \(x \ge x_0\), we have
\[
u_e(x) = \int_{x_0}^{x} u_e'(t) \, dt, \qquad u_e'(x) = \int_{x_0}^{x} F_e(t) u_e(t) \, dt.
\]
Consequently,
\[
|u_e(x)| + |u_e'(x)| \le \int_{x_0}^{x} (1 + |F_e(t)|) \bigl(|u_e(t)| + |u_e'(t)|\bigr) \, dt.
\]
By Gronwall's inequality (see \cite{Walter2013}), \(u_e = 0\) on \([x_0, L_e]\). Similarly, \(u_e = 0\) on \([0, x_0]\). If \(x_0\) lies in the interior of a half-line, we apply the same argument on arbitrarily large intervals \([0, R]\) containing \(x_0\)
and obtain \(u_e \equiv 0\) on the entire half-line. Hence, whether \(x_0\) is an interior point or a vertex, there exists \(v \in \mathcal{V}\) such that \(u(v) = 0\). By $u\geq0$, for each
edge \(e\) incident to the vertex \(v\), we have
\[
\partial_0 u_e(v) \ge 0.
\]
By the vertex condition,
\[
\sum_{e \prec v} \partial_0 u_e(v) = \alpha(v)u(v) = 0.
\]
Thus every incident endpoint has zero outward derivative,
including both endpoints of any loop at $v$.
By the same Gronwall argument, $u$ vanishes identically
on every edge incident to $v$.
Repeating this argument at each adjacent vertex and
using the connectedness of $\mathcal{G}$, we obtain
$u\equiv0$ on $\mathcal{G}$, which contradicts
$M[u]=\mu>0$. Hence $u>0$ on $\mathcal{G}$.
\qed

\section{Proof of Theorem  \ref{Thm1.2}}\label{section4}\setcounter{equation}{0}\setcounter{step}{0}

Our argument is inspired by the proof of
\cite[Theorem~2.3]{Lin2017}.
We write $E_J$ for the energy functional in \eqref{functional}
with intensity $J$ and retain the notation $E=E_I$.

\begin{proof}
Fix $\Gamma<0$ and a mass $\mu$ in the range of
Theorem~\ref{Thm1.1} for the constant intensity $I_1$.
If $I(x)\equiv I_1$, the conclusion follows from
Theorem~\ref{Thm1.1}.
We may therefore assume that $I(x)\not\equiv I_1$.

By Theorem~\ref{Thm1.1}, there exists a strictly
positive minimizer $u_1$ for $m_\mu(\Gamma,I_1)$.
By continuity, $I(x)>I_1$ on a set of positive measure.
Since $u_1>0$ and $\Gamma<0$, we obtain
\begin{align*}
E_I[u_1]-E_{I_1}[u_1]
&=-\Gamma\int_{\mathcal{G}}\left[
\ln\left(1+\frac{|u_1|^2}{1+I(x)}\right)
-\ln\left(1+\frac{|u_1|^2}{1+I_1}\right)\right]\,dx<0.
\end{align*}
Since $m_\mu(\Gamma,I)\leq E_I[u_1]$ and
$E_{I_1}[u_1]=m_\mu(\Gamma,I_1)$, it follows that
\begin{equation}
	m_\mu(\Gamma,I)<m_{\mu}(\Gamma, I_1).
	\label{energy compare}
\end{equation}
Since the logarithm in \eqref{functional} is nonnegative,
the estimate \eqref{functional coercive} also holds for
variable $I$. Hence,
$m_\mu(\Gamma,I)>-\infty$ and every minimizing sequence
for $m_\mu(\Gamma,I)$ is bounded in $H^1(\mathcal{G})$.
Let $\{u_n\}_{n\in\mathbb{N}}$ be such a sequence.
Then, up to a subsequence, there exists
$u\in H^1(\mathcal{G})$ such that
$u_n\rightharpoonup u$ in $H^1(\mathcal{G})$.

Suppose that $u=0$. By Lemma~\ref{Lem2.9},
for every $y\in\mathcal{G}$, $R>0$ and
$2\leq q\leq\infty$, we have
\begin{equation}
    u_n\to0\quad\text{in}\quad L^q(B_R(y)).
    \label{ball}
\end{equation}
First, we prove that
\begin{equation}
	\int_{\mathcal{G}} \left[ \ln\left(1 + \frac{|u_{n}|^2}{1 + I(x)}\right) - \ln\left(1 + \frac{|u_{n}|^2}{1 + I_1}\right) \right] \, dx \to 0\quad\text{as } n\to\infty.
	\label{key limit}
\end{equation}
Since $|\mathcal{E}|<\infty$ and $\lim\limits_{x\to\infty} I(x)=I_1$ on every half-line, for any $\varepsilon>0$ there exist \(y\in\mathcal{G}\) and \(R_0>0\) such that, in \(\mathcal{G}\setminus B_{R_0}(y)\), we have
\begin{equation}
	|I(x) - I_1| < \varepsilon.
	\label{I}
\end{equation}
By \eqref{I}, $-1<I_1\le I(x)\le I_2$ and the mean value theorem,
\begin{align*}
	\Bigg| \int_{\mathcal{G}\setminus B_{R_0}(y)} \left[\ln\left(1 + \frac{|u_n|^2}{1+I_1}\right) - \ln\left(1 + \frac{|u_n|^2}{1+I(x)}\right)\right]\,dx \Bigg|	&\leq\int_{\mathcal{G}\setminus B_{R_0}(y)} \frac{|I(x) - I_1| |u_n|^2}{(1+I_1)(1+I(x))}\,dx\\
	&\leq\frac{\varepsilon}{(1+I_1)^2}\int_{\mathcal{G}} |u_n|^2\,dx=\frac{\varepsilon \mu}{(1+I_1)^2}.
\end{align*}
By \eqref{ball},
\begin{equation*}
	\bigg| \int_{B_{R_0}(y)} \left[\ln\left(1 + \frac{|u_n|^2}{1+I_1}\right) - \ln\left(1 + \frac{|u_n|^2}{1+I(x)}\right)\right]\,dx \bigg|
	\leq\int_{B_{R_0}(y)} \frac{|I(x) - I_1| |u_n|^2}{(1+I_1)(1+I(x))}\,dx\to0.
\end{equation*}
With this choice of $R_0$, there exists $n_0\in\mathbb N$
such that, for all $n\geq n_0$,
\begin{equation*}
	\bigg| \int_{\mathcal{G}} \left[\ln\left(1 + \frac{|u_n|^2}{1+I_1}\right) - \ln\left(1 + \frac{|u_n|^2}{1+I(x)}\right)\right]\,dx \bigg|\leq C\varepsilon.
\end{equation*}
This proves \eqref{key limit}. Hence,
\begin{align*}
	m_\mu(\Gamma,I)&=Q[u_n]+ \Gamma\int_{\mathcal{G}} |u_{n}|^2 \, dx	- \Gamma\int_{\mathcal{G}} \ln\left(1 + \frac{|u_{n}|^2}{1 + I(x)}\right) \, dx+o_n(1)\\
	&=Q[u_n]+ \Gamma\int_{\mathcal{G}} |u_{n}|^2 \, dx	- \Gamma\int_{\mathcal{G}} \ln\left(1 + \frac{|u_{n}|^2}{1 + I_1}\right) \, dx+o_n(1)\\
	&\geq m_{\mu}(\Gamma, I_1)+o_n(1).
\end{align*}
Letting $n\to\infty$, we obtain
\[
m_\mu(\Gamma,I)\geq m_\mu(\Gamma,I_1),
\]
contrary to \eqref{energy compare}.
Thus, $u\neq0$.

We next prove that $M[u]=\mu$.
Suppose, by contradiction, that
$A:=\|u\|_{L^2(\mathcal{G})}^2\in(0,\mu)$.
Set $v_n=u_n-u$. Then $v_n\rightharpoonup0$
in $H^1(\mathcal{G})$ and
$\|v_n\|_{L^2(\mathcal{G})}^2\to\mu-A>0$.
In particular, the normalized remainders
$\frac{\sqrt{\mu}}{\|v_n\|_{L^2(\mathcal{G})}}v_n$
are well defined for all sufficiently large $n$
and bounded in $H^1(\mathcal{G})$.
By Lemma~\ref{Lem2.9}, for every $R>0$,
$y\in\mathcal{G}$ and $2\leq q\leq\infty$, we have
\begin{equation}
    \|v_n\|_{L^q(B_R(y))}\to0.
    \label{B_{Rv}}
\end{equation}

We claim that
\begin{equation}
	m_\mu(\Gamma,I)=E[u_n]+o_n(1)\geq\frac{A}{\mu}E \left[\sqrt{\frac{\mu}{A}}u\right]+\left(1-\frac{A}{\mu}\right) E\left[\frac{\sqrt{\mu}}{\|v_{n}\|_{L^2(\mathcal{G})}}v_{n}\right]+o_n(1).
	\label{key2}
\end{equation}
By the weak convergence of $v_n$ to zero in
$H^1(\mathcal{G})$ and the continuity of $q$,
we have $q(v_n,u)\to0$. Hence,
$Q[u_n]=Q[u]+Q[v_n]+o_n(1)$.
Using the boundedness of the normalized remainders
and the fact that $\|v_n\|_{L^2(\mathcal{G})}^2\to\mu-A$,
we obtain
\begin{equation*}
	\begin{split}
		Q[u_n]
		&=\frac{A}{\mu}
		Q\left[\sqrt{\frac{\mu}{A}}\,u\right]
		+\frac{\|v_n\|_{L^2(\mathcal{G})}^2}{\mu}
		Q\left[
		\frac{\sqrt{\mu}}{\|v_n\|_{L^2(\mathcal{G})}}\,v_n
		\right]+o_n(1)\\
		&=\frac{A}{\mu}
		Q\left[\sqrt{\frac{\mu}{A}}\,u\right]
		+\left(1-\frac{A}{\mu}\right)
		Q\left[
		\frac{\sqrt{\mu}}{\|v_n\|_{L^2(\mathcal{G})}}\,v_n
		\right]+o_n(1).
	\end{split}
\end{equation*}

Similarly, by the boundedness of
$\frac{I(x)}{1+I(x)}$ and the weak convergence of
$v_n$ to $0$ in $L^2(\mathcal{G})$, we have
\[
\int_{\mathcal{G}}
\frac{I(x)}{1+I(x)}\overline{u}v_n\,dx\to0.
\]
Hence,
\begin{equation*}
	\begin{split}
		&\Gamma\int_{\mathcal{G}} \frac{I(x)}{1+I(x)} |u_n|^2 \, dx\\
		&=\frac{A}{\mu}\Gamma\int_{\mathcal{G}}
		\frac{I(x)}{1+I(x)}
		\left|\sqrt{\frac{\mu}{A}}u\right|^2 \, dx +\frac{\|v_n\|_{L^2(\mathcal{G})}^2}{\mu}\Gamma
		\int_{\mathcal{G}}\frac{I(x)}{1+I(x)}
		\left|\frac{\sqrt{\mu}}{\|v_n\|_{L^2(\mathcal{G})}}v_n\right|^2 \, dx
		+o_n(1)\\
		&=\frac{A}{\mu}\Gamma\int_{\mathcal{G}}
		\frac{I(x)}{1+I(x)}
		\left|\sqrt{\frac{\mu}{A}}u\right|^2 \, dx +\left(1-\frac{A}{\mu}\right)\Gamma
		\int_{\mathcal{G}}\frac{I(x)}{1+I(x)}
		\left|\frac{\sqrt{\mu}}{\|v_n\|_{L^2(\mathcal{G})}}v_n\right|^2 \, dx
		+o_n(1).
	\end{split}
\end{equation*}

Set
\[
\widetilde{u}_n=\frac{u_n}{\sqrt{1+I(x)}},
\quad
\widetilde{v}_n=\frac{v_n}{\sqrt{1+I(x)}},
\quad
\widetilde{u}=\frac{u}{\sqrt{1+I(x)}}.
\]
To establish \eqref{key2}, it remains to prove that
\begin{equation}
	\begin{split}
		&\Gamma\int_{\mathcal{G}}\left[ |\widetilde{u}_n|^2-\ln\left(1+|\widetilde{u}_n|^2\right)\right] \, dx\\& \geq \frac{A}{\mu}\Gamma\int_{\mathcal{G}}\left[\middle|\sqrt{\frac{\mu}{A}} \widetilde{u}\middle|^2-\ln\left(1+\middle|\sqrt{\frac{\mu}{A}}\widetilde{u}\middle|^2\right) \right]\, dx\\ &+\left(1-\frac{A}{\mu}\right)\Gamma \int_{\mathcal{G}}\left[\middle|\frac{\sqrt{\mu}}{\|v_n\|_{L^2(\mathcal{G})}}\widetilde{v}_n\middle|^2-\ln\left(1+\middle|\frac{\sqrt{\mu}}{\|v_n\|_{L^2(\mathcal{G})}}\widetilde{v}_n\middle|^2\right) \right] \, dx+o_n(1).
	\end{split}
	\label{remaining term}
\end{equation}
To this end, we first show that
\begin{equation}
    \int_{\mathcal{G}}|uv_n|\,dx\to0.
    \label{v_n u}
\end{equation}
Fix $y\in\mathcal{G}$. Since $u\in L^2(\mathcal{G})$,
for every $\varepsilon>0$, there exists $R>0$
such that
\[
\int_{\mathcal{G}\setminus B_R(y)}|u|^2\,dx
\leq\varepsilon^2.
\]
By H\"older's inequality and \eqref{B_{Rv}},
for all sufficiently large $n$, we have
	\begin{align*}
		\int_{\mathcal{G}} |u v_n| \, dx&=\int_{\mathcal{G}\setminus B_R(y)}  |u v_n| \, dx+	\int_{B_R(y)} |v_n u| \, dx
		\le \|v_n\|_{L^2(\mathcal{G}\setminus B_R(y))} \|u\|_{L^2(\mathcal{G}\setminus B_R(y))}
		+ \|v_n\|_{L^2(B_R(y))} \|u\|_{L^2(B_R(y))} \\
		&\leq C\varepsilon.
	\end{align*}
By the arbitrariness of $\varepsilon$,
we obtain \eqref{v_n u}.

Let $f(s)=s-\ln(1+s)$ for $s\geq0$.
Since $0\leq f'(s)<1$ for $s\geq0$ and
$\|v_n\|_{L^2(\mathcal{G})}^2\to\mu-A$,
by the mean value theorem and \eqref{v_n u}, we obtain
\begin{align*}
	&\left|\int_{\mathcal{G}} f\!\left(|\widetilde{u}_n|^2\right)  \, dx-\int_{\mathcal{G}} f\!\left( \frac{A}{\mu}\left(\frac{\mu}{A}|\widetilde{u}|^2\right) + \left(1-\frac{A}{\mu}\right)\left(\frac{\mu}{\|v_n\|_{L^2(\mathcal{G})}^2}|\widetilde{v}_n|^2\right)\right) \, dx \right|\\
	\le &\int_{\mathcal{G}}\left||\widetilde{u}_n|^2-|\widetilde{u}|^2-\left(1-\frac{A}{\mu}\right)\left(\frac{\mu}{\|v_n\|_{L^2(\mathcal{G})}^2}|\widetilde{v}_n|^2 \right)\right| \, dx \\
	\leq&2\int_{\mathcal{G}}\left|\frac{v_n\, u}{1+I_1}\right| \, dx +\int_{\mathcal{G}}\left|\left(1-\frac{\mu-A}{\mu}\cdot\frac{\mu}{\|v_n\|_{L^2(\mathcal{G})}^2}\right)\frac{|v_n|^2}{1+I_1}\right| \, dx\rightarrow0 \qquad\text{as } n\to\infty.
\end{align*}
Since $\Gamma<0$ and $0<\frac{A}{\mu}<1$,
by the convexity of $f$, we obtain
\begin{align*}
&\Gamma\int_{\mathcal{G}}\left[|\widetilde{u}_n|^2-\ln\left(1+|\widetilde{u}_n|^2\right) \right]\, dx =\Gamma\int_{\mathcal{G}} f\!\left(|\widetilde{u}_n|^2\right)\, dx\\
&=\Gamma\int_{\mathcal{G}}f\!\left( \frac{A}{\mu}\left(\frac{\mu}{A}|\widetilde{u}|^2\right) + \left(1-\frac{A}{\mu}\right)\left(\frac{\mu}{\|v_n\|_{L^2(\mathcal{G})}^2}|\widetilde{v}_n|^2\right)\right) \, dx+o_n(1)\\
&\geq\Gamma\int_{\mathcal{G}}\left[\frac{A}{\mu}f\! \left(\frac{\mu}{A}|\widetilde{u}|^2\right) + \left(1-\frac{A}{\mu}\right)f\!\left(\frac{\mu}{\|v_n\|_{L^2(\mathcal{G})}^2}|\widetilde{v}_n|^2\right)\right] \, dx +o_n(1)\\
&= \frac{A}{\mu}\Gamma\int_{\mathcal{G}}\left[\middle|\sqrt{\frac{\mu}{A}} \widetilde{u}\middle|^2-\ln\left(1+\middle|\sqrt{\frac{\mu}{A}}\widetilde{u}\middle|^2\right) \right]\, dx\\
&+\left(1-\frac{A}{\mu}\right)\Gamma \int_{\mathcal{G}}\left[\middle|\frac{\sqrt{\mu}}{\|v_n\|_{L^2(\mathcal{G})}}\widetilde{v}_n\middle|^2-\ln\left(1+\middle|\frac{\sqrt{\mu}}{\|v_n\|_{L^2(\mathcal{G})}}\widetilde{v}_n\middle|^2\right) \right] \, dx+o_n(1).
\end{align*}
This proves \eqref{remaining term} and hence
\eqref{key2}.

In what follows, we compare the energy of the normalized
remainder with the infimum $m_\mu(\Gamma,I_1)$.
Since $v_n\rightharpoonup0$ in $H^1(\mathcal{G})$
and
\[
\|v_n\|_{L^2(\mathcal{G})}^2\to\mu-A>0,
\]
we have
\[
\frac{\sqrt{\mu}}{\|v_n\|_{L^2(\mathcal{G})}}v_n
\rightharpoonup0
\quad\text{in }H^1(\mathcal{G}).
\]
Arguing as in the proof of \eqref{key limit},
we obtain
\begin{equation}
\int_{\mathcal{G}}
\left[
\ln\left(
1+\frac{\mu|v_n|^2}
{\|v_n\|_{L^2(\mathcal{G})}^2(1+I(x))}
\right)
-\ln\left(
1+\frac{\mu|v_n|^2}
{\|v_n\|_{L^2(\mathcal{G})}^2(1+I_1)}
\right)
\right]\,dx
\to0
\qquad\text{as }n\to\infty.
\label{eq:key2}
\end{equation}
By \eqref{eq:key2} and the definition of
$m_\mu(\Gamma,I_1)$, it follows that
\begin{equation}
\begin{aligned}
E\left[\frac{\sqrt{\mu}}
{\|v_n\|_{L^2(\mathcal{G})}}v_n\right]
&=E_{I_1}\left[\frac{\sqrt{\mu}}
{\|v_n\|_{L^2(\mathcal{G})}}v_n\right]+o_n(1)\\
&\geq m_\mu(\Gamma,I_1)+o_n(1).
\end{aligned}
\label{v}
\end{equation}
Combining \eqref{key2} and \eqref{v}, we obtain
\begin{align*}
	m_\mu(\Gamma,I)&=E[u_n]+o_n(1)
	\geq \frac{A}{\mu}E\left[\sqrt{\frac{\mu}{A}}u\right]+\left(1-\frac{A}{\mu}\right) E\left[\frac{\sqrt{\mu}}{\|v_{n}\|_{L^2(\mathcal{G})}}v_{n}\right] +o_n(1)\\
	&\geq \frac{A}{\mu} m_\mu(\Gamma,I)+\left(1-\frac{A}{\mu}\right) m_\mu(\Gamma,I_1)+o_n(1).
\end{align*}
Letting $n\to\infty$, we deduce that
\[
m_\mu(\Gamma,I)
\geq \frac{A}{\mu}m_\mu(\Gamma,I)
+\left(1-\frac{A}{\mu}\right)m_\mu(\Gamma,I_1).
\]
Since $0<A<\mu$, it follows that
\[
m_\mu(\Gamma,I)\geq m_\mu(\Gamma,I_1),
\]
which contradicts \eqref{energy compare}.
Therefore, $M[u]=\mu$. Since $u_n\rightharpoonup u$
in $L^2(\mathcal{G})$ and $M[u_n]=M[u]$,
we conclude that $u_n\to u$ in $L^2(\mathcal{G})$.
Applying \eqref{GN1} in Lemma~\ref{lem:GN} with $q=2$
to $u_n-u$ and using boundedness in $H^1(\mathcal{G})$,
we obtain $u_n\to u$ in $L^p(\mathcal{G})$ for $2<p\leq\infty$.
Since $I(x)\geq I_1>-1$, the maps
$t\mapsto t-\ln(1+\frac{t}{1+I(x)})$ are Lipschitz on
$[0,\infty)$ with a common Lipschitz constant
$1+\frac{1}{1+I_1}$. Arguing as in Step~\ref{St5}
of the proof of Theorem~\ref{Thm1.1}, we obtain
\[
m_\mu(\Gamma,I)
=\lim_{n\to\infty}E[u_n]
\geq E[u]\geq m_\mu(\Gamma,I).
\]
Thus, $u$ is a minimizer and
$\|u_n'\|_{L^2(\mathcal{G})}
\to\|u'\|_{L^2(\mathcal{G})}$.
Together with the strong convergence in $L^2(\mathcal{G})$
and the weak convergence in $H^1(\mathcal{G})$,
this implies that
\[
u_n\to u\quad\text{in }H^1(\mathcal{G}).
\]
As before, this proves the precompactness of
every minimizing sequence.

By replacing $u$ with $|u|$, we may assume that
$u\geq0$. Since $I(x)\geq I_1>-1$, the map
\[
g(x,z)=\frac{I(x)+|z|^2}{1+I(x)+|z|^2}z
\]
is globally Lipschitz continuous with respect to
$z$, uniformly in $x\in\mathcal{G}$.
Thus, arguing as in Step~\ref{St6} of the proof
of Theorem~\ref{Thm1.1}, we conclude that $u$
satisfies \eqref{Eq:NLS} for some
$\lambda\in\mathbb{R}$ and is strictly positive
on $\mathcal{G}$.
\end{proof}

\medskip

\section*{Declarations}

\subsection*{Funding}
\begingroup\emergencystretch=2em
This work was supported in part by the National Natural
Science Foundation of China (Grant No.~12471102),
the Natural Science Foundation of Jilin Province
(Grant No.~20250102004JC), and the Research Project of the
Education Department of Jilin Province (Grant No.~JJKH20250296KJ).\par\endgroup

\subsection*{Competing interests}
The authors declare that they have no conflict of interest.

\subsection*{Data availability}
Data sharing is not applicable to this article as no datasets were generated or analysed during the current study.

\subsection*{Declaration of AI use}
The authors used ChatGPT (OpenAI) to assist with language
editing, manuscript formatting, and the review of mathematical
arguments. The authors reviewed and revised the resulting
material and take full responsibility for the final manuscript.

\end{document}